\documentclass[11pt,a4paper,reqno]{amsart}
\usepackage{amsmath,amssymb,amsthm}
\usepackage[margin=1in]{geometry}
\usepackage{cite}
\usepackage[colorlinks=true,
            linkcolor=blue,
            citecolor=blue,
            urlcolor=blue]{hyperref}

\newtheorem{theorem}{Theorem}[section]
\newtheorem{proposition}[theorem]{Proposition}
\newtheorem{lemma}[theorem]{Lemma}
\newtheorem{corollary}[theorem]{Corollary}
\theoremstyle{remark}
\newtheorem{remark}[theorem]{Remark}

\newcommand{\R}{\mathbb R}
\newcommand{\C}{\mathbb C}
\newcommand{\F}{\mathbb F}
\newcommand{\one}{\mathbf 1}
\newcommand{\norm}[1]{\lVert #1\rVert_{\infty}}
\newcommand{\Sp}{S^{+}}

\title[Characterization of Riemannian metrics]{Characterization of Riemannian metrics via positive unit spheres of $C^\infty(M)$}
\author{Min-Ruei Lin}
\address{Department of Applied Mathematics, National Sun Yat-sen University, Kaohsiung 80424, Taiwan; and Graduate School of Science and Technology, Niigata University, Niigata 950--2181, Japan}
\email{m082030021@student.nsysu.edu.tw}

\begin{document}
\begin{abstract}
For each nonempty closed Riemannian manifold $M$ and $\F\in\{\R,\C\}$, we equip $C^\infty(M,\F)$ with a Fr\'echet metric defined as the maximum of the uniform distance and a weighted supremum of bounded transforms of cumulative covariant-derivative norms, using a positive null sequence of weights.
For common weights bounded above by $1/2$, every surjective isometry between the positive spheres is induced by a unique Riemannian isometry and extends uniquely to an $\F$-linear isometry.
For common weights bounded above by one, the Riemannian metric on a fixed nonempty closed smooth manifold is uniquely determined by the distances from elements of the common positive sphere to the constant function one.
We also extend the rigidity theorem to smooth function spaces augmented by finitely many isolated points.
\end{abstract}
\maketitle

\section{Introduction}\label{sec:intro}
The reconstruction of geometric structures from function spaces is a fundamental problem in analysis and differential geometry.
Mr\v{c}un~\cite{Mrcun} showed that every algebra isomorphism between the algebras of smooth functions on two smooth Hausdorff manifolds is induced by a unique diffeomorphism.
Thus, for a smooth Hausdorff manifold $M$, the algebra $C^\infty(M,\R)$ determines $M$ up to diffeomorphism.
However, this algebra alone cannot distinguish different Riemannian metrics on the same smooth manifold.

The recovery of the Riemannian structure therefore requires additional structure.
For example, on a Riemannian manifold, the carr\'e du champ associated with the Laplace--Beltrami operator recovers the pointwise inner product of differentials (see Bakry, Gentil, and Ledoux~\cite{BGL}).
Connes~\cite{Connes} reconstructed smooth compact oriented manifolds and their Riemannian structures from commutative spectral triples satisfying suitable axioms.
Another approach is to recover the Riemannian structure from the metric geometry of function spaces.
For a compact Riemannian manifold $M$, Kawamura~\cite{Kaw2} showed that, with respect to certain first-derivative norms on $C^1(M,\R^d)$, every surjective linear self-isometry mapping constant functions to constant functions is a generalized weighted composition operator whose symbol is a Riemannian isometry.
For norms involving restrictions to compact submanifolds, his results under additional regularity assumptions yield a Riemannian homothety, which is a Riemannian isometry when neither distinguished submanifold is a singleton~\cite{Kaw}.
These results motivate the question of whether the Riemannian structure of a closed manifold can be recovered from distances between nonnegative smooth functions of uniform norm one, without assuming linearity, multiplicativity, or preservation of a differential operator.

This question leads to the positive-sphere variant of Tingley's problem, studied for positive operators by Peralta~\cite{Per}.
For the uniform norm, Leung, Ng, and Wong~\cite{LNW} showed that surjective isometries between the positive spheres of continuous functions on compact Hausdorff spaces are induced by homeomorphisms.
Ezumi, Lin, and Miura~\cite{ELM} obtained the corresponding result for continuous functions vanishing at infinity.
While the uniform norm allows the recovery of the underlying topological space, it does not encode the Riemannian metric.
In the smooth Fr\'echet setting, Lin~\cite[Theorem~2.1]{Lin} classified positive-sphere isometries of $C^\infty([0,1],\F)$ for a family of metrics defined using anchored derivative norms and established their unique $\F$-linear isometric extensions, where $\F$ is $\R$ or $\C$.
For the pointwise positive sphere, these isometries are induced by the identity or reflection of the interval; reflection is admissible exactly when $p=\infty$ or the anchor is the midpoint, where $p$ is the exponent in the anchored norms.

For Fr\'echet spaces, Chalendar, Oger, and Partington~\cite{COP} studied conditions under which a linear isometry for a metric defined by a weighted sum of bounded transforms preserves the individual defining seminorms.
Here we consider $C^\infty(M,\F)$ on nonempty closed Riemannian manifolds $M$, equipped with metrics defined as the maximum of the uniform distance and a bounded weighted term involving cumulative covariant-derivative norms.
For positive null weights bounded by one half, the large-scale uniform geometry allows us to reconstruct point evaluations through peak and zero fibers and obtain a composition representation induced by a diffeomorphism.
At suitable smaller scales, a single finite-order cumulative norm can be isolated; localized oscillations then recover the pointwise cotangent norm, even if the isolated norm involves derivatives of order greater than one.

Theorem~\ref{main} classifies surjective isometries between the positive spheres and establishes their unique $\F$-linear isometric extensions.
Corollary~\ref{metricuniqueness} further shows that a Riemannian metric on a fixed closed smooth manifold is determined by the distances from elements of the common positive sphere to the constant function one, even under the weaker weight bound $W\le1$, where $W$ is the maximal weight.
Theorem~\ref{augprop} extends the rigidity result to smooth function spaces augmented by finitely many isolated points.

Section~\ref{sec:metric} establishes the basic metric properties and the finite-order isolation mechanism.
Sections~\ref{sec:evaluations} and~\ref{sec:riemannian} recover the smooth and Riemannian structures, respectively.
Section~\ref{sec:augmentation} treats the augmented spaces.

\section{Structure of the Fr\'echet metric}\label{sec:metric}

To encode the Riemannian structure while retaining the uniform geometry at large scales, we combine the uniform distance with a bounded weighted term involving covariant derivatives (see~\cite{Muller} for related constructions of compatible metrics).
Unlike a sum, the maximum of the two terms preserves the uniform distance above a fixed threshold.
The use of cumulative derivative norms also permits the isolation of a single finite-order norm at suitable intermediate scales.

Unless otherwise stated, $M$ and $N$ are nonempty closed Riemannian manifolds, possibly disconnected.
All connected components of each manifold have the same dimension.
For $\F=\R$ or $\C$, write $C^\infty(M,\F)$ for the space of smooth $\F$-valued functions on $M$, and denote by $\one$ the constant function identically equal to $1$.
Write $g_M,g_N$ for the Riemannian metrics and $\nabla_M,\nabla_N$ for their Levi-Civita connections and the induced connections on tensor bundles.
For scalar-valued functions, we set $\nabla_M^0h=h$, $\nabla_Mh=dh$, and define higher covariant derivatives recursively by
\[
 \nabla_M^{j+1}h=\nabla_M(\nabla_M^j h).
\]
In the complex case, the connections are extended complex-linearly.
The uniform tensor norms are defined by $\|T\|_\infty=\sup_{x\in M}|T_x|_{g_M}$, where the pointwise norms are the Hilbert--Schmidt norms induced by $g_M$, with the corresponding Hermitian norms on complexified tensor bundles.

For $n\ge0$, set
\[
 q_n^M(h)=\max_{0\le j\le n}\norm{\nabla_M^j h},
\]
and use the analogous notation on $N$.
These cumulative norms satisfy
\[
 q_0^M(h)=\norm h,\qquad
 q_n^M(h)\le q_{n+1}^M(h).
\]

Let $\phi(t)=t/(1+t)$ for $t\ge0$, and fix a sequence of weights $(w_n)_{n\ge1}$, common to both manifolds, satisfying
\[
 w_n>0,\qquad w_n\longrightarrow0.
\]
Write $W=\sup_{n\ge1}w_n$.
We assume $W\le1$ throughout, imposing a stronger bound where needed for the reconstruction of point evaluations.

Define
\begin{equation}\label{metric}
 H_M(h):=\sup_{n\ge1}w_n\phi(q_n^M(h)),\qquad
 \rho_M(f,g):=\max\{\norm{f-g},H_M(f-g)\}.
\end{equation}

\begin{lemma}\label{basic}
The function $\rho_M$ defines a complete translation-invariant metric on $C^\infty(M,\F)$ inducing its usual Fr\'echet topology.
Moreover,
\[
 H_M(h)<W
 \qquad(h\in C^\infty(M,\F)).
\]
\end{lemma}

\begin{proof}
The function $\phi$ is increasing and subadditive, since
\[
 \phi(s+t)
 =\frac{s+t}{1+s+t}
 \le\frac{s}{1+s}+\frac{t}{1+t}
 =\phi(s)+\phi(t)
 \qquad(s,t\ge0).
\]
Together with the triangle inequality for each $q_n^M$, this gives
\[
 H_M(f+g)\le H_M(f)+H_M(g).
\]
Consequently, $\rho_M(f+g,0)\le\rho_M(f,0)+\rho_M(g,0)$.
The remaining metric axioms and translation invariance follow directly from \eqref{metric}.

By compactness, $M$ admits a finite cover by coordinate neighborhoods whose closures are contained in coordinate charts.
On these closures, the components of covariant and partial derivatives up to any fixed order are related by linear combinations with smooth bounded coefficients, and the corresponding tensor norms are uniformly equivalent.
Hence the cumulative norms $q_n^M$ generate the usual Fr\'echet topology.

For every $n\ge1$,
\[
 w_n\phi(q_n^M(h))\le\rho_M(h,0),
\]
whereas, for every $m\ge1$, the monotonicity of the cumulative norms gives
\[
 \rho_M(h,0)\le
 \max\left\{
   \norm h,\,
   W\phi(q_m^M(h)),\,
   \sup_{n>m}w_n
 \right\}.
\]
Since $\phi$ is strictly increasing with $\phi(0)=0$, $w_n>0$, and $w_n\to0$, these inequalities imply that
\[
 \rho_M(h_k,0)\longrightarrow0
 \quad\Longleftrightarrow\quad
 q_n^M(h_k)\longrightarrow0
 \quad\text{for every }n\ge1.
\]
Hence $\rho_M$ induces the usual Fr\'echet topology.

The lower bound above implies that every $\rho_M$-Cauchy sequence is Cauchy with respect to each $q_n^M$.
Completeness in the usual Fr\'echet topology and the preceding equivalence then give convergence in $\rho_M$.

Finally, since $w_n\to0$, choose $m\ge1$ such that $\sup_{n>m}w_n<W$.
As $\phi(t)<1$ for every $t\ge0$, we obtain
\[
 H_M(h)\le
 \max\left\{
   \max_{1\le n\le m}w_n\phi(q_n^M(h)),
   \sup_{n>m}w_n
 \right\}<W.
\]
\end{proof}

The following proposition describes how derivative constraints enter at different metric scales. For analogous ball formulas in the anchored interval setting, see~\cite[Appendix~A, Proposition~A.1]{Lin}.

\begin{proposition}\label{metricstructure}
For every $r>0$, the open and closed balls centered at zero are given by
\begin{align}
 \{h:\rho_M(h,0)<r\}
 &=
 \left\{
 h:\norm h<r,\ 
 q_n^M(h)<\frac{r}{w_n-r}
 \text{ whenever }w_n>r
 \right\},
 \label{openball}\\
 \{h:\rho_M(h,0)\le r\}
 &=
 \left\{
 h:\norm h\le r,\ 
 q_n^M(h)\le\frac{r}{w_n-r}
 \text{ whenever }w_n>r
 \right\}.
 \label{closedball}
\end{align}
In particular, all open and closed $\rho_M$-balls are convex, and
\begin{equation}\label{largedistance}
 \rho_M(f,g)=\norm{f-g}
 \qquad\text{whenever either }
 \rho_M(f,g)\ge W
 \text{ or }\norm{f-g}\ge W.
\end{equation}

Moreover, with $\bar w_j=\sup_{n\ge j}w_n$, $j\ge1$, the metric admits the equivalent representation
\begin{equation}\label{derivativeonly}
 \rho_M(f,g)=
 \max\left\{
   \norm{f-g},
   \sup_{j\ge1}\bar w_j\phi(\norm{\nabla_M^j(f-g)})
 \right\}.
\end{equation}
\end{proposition}

\begin{proof}
For any $n$ with $w_n\le r$, we have $w_n\phi(q_n^M(h))<r$ for every $h\in C^\infty(M,\F)$.
For $w_n>r$,
\[
 w_n\phi(q_n^M(h))<r
 \quad\Longleftrightarrow\quad
 q_n^M(h)<\frac{r}{w_n-r},
\]
and the analogous equivalence holds with non-strict inequalities.

Since $w_n\to0$, only finitely many indices satisfy $w_n\ge r/2$, while the supremum over the remaining indices is at most $r/2$.
Thus strict inequalities for the individual weighted terms imply a strict inequality for their supremum.
Together with \eqref{metric}, this proves \eqref{openball} and \eqref{closedball}.

The convexity of the balls follows from these formulas, the convexity of norm balls, and translation invariance.
By Lemma~\ref{basic}, $H_M(f-g)<W$, so \eqref{largedistance} follows directly from \eqref{metric}.

Finally, by monotonicity of $\phi$ and the definition of $q_n^M$,
\[
 H_M(h)
 =\sup_{n\ge1}
   \max_{0\le j\le n}
   w_n\phi(\norm{\nabla_M^j h})
 =\max\left\{
   W\phi(\norm h),\,
   \sup_{j\ge1}\bar w_j\phi(\norm{\nabla_M^j h})
 \right\}.
\]
Since $W\le1$, we have $W\phi(\norm h)\le\norm h$.
Substitution into \eqref{metric} yields \eqref{derivativeonly}.
\end{proof}

Thus the large-scale geometry is independent of the Riemannian structure, whereas smaller radii impose finitely many differential constraints.
Of particular importance is the range of radii immediately below $W$.
Since the weights form a positive null sequence, their maximum is attained at only finitely many indices. Put
\[
 J=\max\{n\ge1:w_n=W\},\qquad
 V=\sup_{n>J}w_n<W.
\]
By monotonicity of the cumulative norms,
\[
 \max_{1\le n\le J}w_n\phi(q_n^M(h))
 =W\phi(q_J^M(h)).
\]
Consequently,
\begin{equation}\label{finiteorder}
 \rho_M(h,0)=\max\left\{
 \norm h,\, W\phi(q_J^M(h)),\,
 \sup_{n>J}w_n\phi(q_n^M(h))\right\}.
\end{equation}
Since the last term is at most $V$, for every $V<r<W$ we have
\begin{equation}\label{isolatedball}
 \{h:\rho_M(h,0)<r\}
 =\left\{h:\norm h<r,\ q_J^M(h)<\frac{r}{W-r}\right\},
\end{equation}
with the corresponding non-strict inequalities for closed balls. In particular,
\begin{equation}\label{isolatednorm}
 \rho_M(h,0)=r,\quad \norm h<r,\quad V<r<W
 \quad\Longrightarrow\quad q_J^M(h)=\frac{r}{W-r}.
\end{equation}
Thus a single finite-order cumulative norm governs the differential constraints for $V<r<W$, without requiring the weights to be decreasing or their maximum to occur at the first index.
This is the basis of the Riemannian reconstruction in Section~\ref{sec:riemannian}.
Although \eqref{derivativeonly} shows that the metric depends on the weights only through their nonincreasing tail envelope, we retain the cumulative-norm representation for the isolation argument.

We now turn to the positive sphere, defined by
\[
 \Sp_M=
 \{f\in C^\infty(M,\F):
   \rho_M(f,0)=1,\ 
   f(x)\in[0,\infty)\ (x\in M)\}.
\]
Since $H_M(f)<W\le1$, we have
\[
 \Sp_M=
 \{f\in C^\infty(M,\R):
   \norm f=1,\ f(x)\ge0\ (x\in M)\}.
\]
Thus the positive sphere is independent of both the Riemannian metric and the admissible weights, allowing different Riemannian metrics on a fixed smooth manifold to be compared on the same set of functions.

For the reconstruction of point evaluations, we shall use the stronger weight condition
\begin{equation}\label{weights}
 w_n>0,\qquad w_n\longrightarrow0,\qquad
 W:=\sup_{n\ge1}w_n\le\tfrac12.
\end{equation}
The reason for the threshold $1/2$ is that, for every $f\in\Sp_M$ and $x\in M$,
\[
 \max\{f(x),1-f(x)\}\ge\tfrac12.
\]
If $M$ contains at least two points, these two quantities are the uniform distances from $f$ to the zero and peak fibers at $x$, respectively.
Under \eqref{weights}, at least one lies in the range where the uniform and Fr\'echet distances agree; see Lemma~\ref{evaluation}.

A mapping $\Delta$ from a subset of $C^\infty(M,\F)$ into $C^\infty(N,\F)$ is called a $(\rho_M,\rho_N)$-isometry if
\[
 \rho_N(\Delta f,\Delta g)=\rho_M(f,g)
\]
for all $f,g$ in its domain.
A Riemannian isometry $\sigma:N\to M$ will mean a diffeomorphism satisfying $\sigma^*g_M=g_N$.

If $M$ has dimension zero, it is a finite discrete space and $q_n^M(h)=\norm h$ for every $n\ge0$.
In this case, $\rho_M$ reduces to the uniform distance.
\section{Reconstruction of point evaluations}\label{sec:evaluations}
We adapt the peak- and zero-fiber method of the interval problem~\cite[Lemmas~4.2--4.3]{Lin}.
The arguments rely on compactness, smooth cutoffs and the large-distance criterion \eqref{largedistance}, rather than the linear order of an interval.
We first reconstruct the fibers under $W\le1$ and then impose \eqref{weights} to recover point evaluations. The details will also be used in Section~\ref{sec:augmentation}.

For $f\in\Sp_M$, define its peak and zero sets by $P(f):=\{x\in M:f(x)=1\}$ and $Z(f):=\{x\in M:f(x)=0\}$, respectively.
These sets are compact, and $P(f)$ is nonempty.
Put
\[
 f^\#:=\{h\in\Sp_M:\rho_M(f,h)<1\}.
\]
For each $x\in M$, define the \textit{peak fiber} and \textit{zero fiber} by
\[
 \mathcal P^M_x:=\{f\in\Sp_M:f(x)=1\},\qquad
 \mathcal Z^M_x:=\{f\in\Sp_M:f(x)=0\}.
\]
We use the same notation on $N$, retaining the superscripts on the fibers to distinguish the two spaces.
In what follows, smooth cutoffs take values in $[0,1]$.
We shall use the standard smooth cutoff property: if $K\subseteq M$ is compact and $U\subseteq M$ is open with $K\subseteq U$, then there exists $\eta\in C^\infty(M,\R)$ such that
\[
 0\le\eta\le1,\qquad
 \eta|_K=1,\qquad
 \operatorname{supp}\eta\subseteq U.
\]

Throughout this section, fix a surjective $(\rho_M,\rho_N)$-isometry $\Delta:\Sp_M\to\Sp_N$.
Since $H_M(h)<1$, compactness gives the distance-one criterion
\begin{equation}\label{sharp}
 h\in f^\#\quad\Longleftrightarrow\quad
 P(h)\cap Z(f)=\varnothing=Z(h)\cap P(f).
\end{equation}

\begin{lemma}\label{order}
For $f,g\in\Sp_M$, we have
\[
 f^\#\subseteq g^\#\qquad\Longleftrightarrow\qquad P(g)\subseteq P(f)\quad\text{and}\quad Z(g)\subseteq Z(f).
\]
\end{lemma}
\begin{proof}
If $P(g)\subseteq P(f)$ and $Z(g)\subseteq Z(f)$, then \eqref{sharp} immediately gives $f^\#\subseteq g^\#$.

Conversely, suppose that $f^\#\subseteq g^\#$.
If $y\in P(g)\setminus P(f)$, choose a smooth cutoff $\eta=1$ on $P(f)$ and vanishing at $y$.
Then $f\eta\in\Sp_M$, $P(f\eta)=P(f)$ and $Z(f\eta)\cap P(f)=\varnothing$.
By \eqref{sharp}, we have $f\eta\in f^\#$.
However, $(f\eta)(y)=0$ and $g(y)=1$, so $f\eta\notin g^\#$, a contradiction.
Hence $P(g)\subseteq P(f)$.

If $y\in Z(g)\setminus Z(f)$, choose a smooth cutoff $\eta=1$ on $P(f)\cup\{y\}$ and $\operatorname{supp}(\eta)\subseteq\{f>0\}$.
Then $\eta\in\Sp_M$, $P(\eta)\cap Z(f)=\varnothing$ and $Z(\eta)\cap P(f)=\varnothing$.
By \eqref{sharp}, we have $\eta\in f^\#$.
Since $\eta(y)=1$ and $g(y)=0$, we have $\eta\notin g^\#$, again a contradiction.
Therefore $Z(g)\subseteq Z(f)$.
\end{proof}

\begin{proposition}\label{fibers}
There is a unique bijection $\sigma:N\to M$ such that
\[
 \Delta(\mathcal P_{\sigma(y)}^M)=\mathcal P_y^N,\qquad
 \Delta(\mathcal Z_{\sigma(y)}^M)=\mathcal Z_y^N\qquad(y\in N).
\]
In particular, $\Delta\one=\one$.
\end{proposition}
\begin{proof}
For each $x\in M$, choose a coordinate chart $(U,\varphi)$ with $\varphi(x)=0$ and a smooth cutoff function $\eta$ compactly supported in $U$ such that $0\le\eta\le1$ and $\eta(x)=1$.
Define
\[
 u_x=\frac{1+\eta e^{-|\varphi|^2}}{2},
\]
where the product $\eta e^{-|\varphi|^2}$ is extended by zero outside $U$.
Then $u_x\in\Sp_M$, $P(u_x)=\{x\}$ and $Z(u_x)=\varnothing$. The same construction applies on $N$.

Fix $x\in M$ and choose $y\in P(\Delta u_x)$.
For every $f\in\mathcal P_x^M$, Lemma~\ref{order} gives $f^\#\subseteq u_x^\#$, since $P(u_x)\subseteq P(f)$ and $Z(u_x)=\varnothing$.
As $\Delta$ is a surjective isometry, $\Delta(f^\#)=(\Delta f)^\#$, and hence $(\Delta f)^\#\subseteq(\Delta u_x)^\#$.
Applying Lemma~\ref{order} on $N$ yields $y\in P(\Delta u_x)\subseteq P(\Delta f)$. Thus
\[
 \Delta(\mathcal P_x^M)\subseteq\mathcal P_y^N.
\]
Applying the same argument to $\Delta^{-1}$ at $y$, we obtain a point $z\in M$ such that
\[
 \mathcal P_x^M\subseteq\Delta^{-1}(\mathcal P_y^N)\subseteq\mathcal P_z^M.
\]
Since $u_x\in\mathcal P_z^M$ and $P(u_x)=\{x\}$, we have $z=x$, so both inclusions are equalities.
Distinct points have distinct peak fibers, as witnessed by the singleton peak functions $u_x$.
Applying the argument to both $\Delta$ and $\Delta^{-1}$ therefore yields a unique bijection $\sigma:N\to M$ satisfying
\[
 \Delta(\mathcal P_{\sigma(y)}^M)=\mathcal P_y^N\qquad(y\in N).
\]

We next recover the zero fibers from the peak fibers.
For $f\in\Sp_M$ and $x\in M$, we claim that
\[
 f(x)=0\qquad\Longleftrightarrow\qquad f^\#\cap\mathcal P_x^M=\varnothing.
\]
If $f(x)=0$, then every $h\in\mathcal P_x^M$ satisfies $h(x)=1$, so $h\notin f^\#$ by \eqref{sharp}.
Conversely, if $f(x)>0$, then $P(u_x)=\{x\}$ is disjoint from $Z(f)$ and $Z(u_x)=\varnothing$.
By \eqref{sharp}, we have $u_x\in f^\#\cap\mathcal P_x^M$.
This characterization is preserved by $\Delta$, since it maps peak fibers and the sets $f^\#$ onto their counterparts on $N$.
Thus $f(\sigma(y))=0$ if and only if $(\Delta f)(y)=0$, giving the zero-fiber correspondence by surjectivity.
Finally, $\one$ is the unique common member of all peak fibers, so $\Delta\one=\one$.
\end{proof}

For the remainder of this section assume \eqref{weights}.
For a nonempty subset $E$ of the positive sphere, write $\operatorname{dist}_{\rho_M}(f,E)=\inf_{g\in E}\rho_M(f,g)$, with analogous notation on $N$.
\begin{lemma}\label{evaluation}
Suppose that \eqref{weights} holds and that $M$ contains at least two points.
For every $x\in M$ and $f\in\Sp_M$, we have
\[
 f(x)=
 \begin{cases}
  1-\operatorname{dist}_{\rho_M}(f,\mathcal P_x^M),&\operatorname{dist}_{\rho_M}(f,\mathcal P_x^M)\ge1/2,\\
  \operatorname{dist}_{\rho_M}(f,\mathcal Z_x^M),&\operatorname{dist}_{\rho_M}(f,\mathcal P_x^M)<1/2.
 \end{cases}
\]
\end{lemma}
\begin{proof}
The lower bounds for the uniform distances to the two fibers follow from $\norm{f-g}\ge|f(x)-g(x)|$.
We show that these bounds are sharp, namely,
\[
 \inf_{g\in\mathcal P_x^M}\norm{f-g}=1-f(x),\qquad
 \inf_{g\in\mathcal Z_x^M}\norm{f-g}=f(x).
\]
Fix $\varepsilon>0$.
Choose a smooth cutoff $\eta$ with $\eta(x)=1$ supported in $\{f>f(x)-\varepsilon\}$.
Then $g=f+(1-f)\eta\in\mathcal P_x^M$ and $\norm{g-f}\le1-f(x)+\varepsilon$.
Since $\varepsilon>0$ is arbitrary, we obtain the first equality.
For the second equality, first suppose that $f(x)<1$.
Choose $y\in P(f)$ and a smooth cutoff $\eta$ with $\eta(x)=1$ supported in $\{f<f(x)+\varepsilon\}\setminus\{y\}$.
The function $g=f(1-\eta)$ satisfies $g(x)=0$ and $g(y)=1$, so $g\in\mathcal Z_x^M$ and $\norm{g-f}\le f(x)+\varepsilon$.
This gives the second equality when $f(x)<1$.
If $f(x)=1$, the zero fiber is nonempty because a smooth cutoff can attain one at another point and vanish at $x$.
Every $g\in\mathcal Z_x^M$ then satisfies $\norm{f-g}=1=f(x)$.

For a nonempty fiber $E$, put $a=\inf_{g\in E}\norm{f-g}$.
If $a\ge1/2$, then \eqref{largedistance} gives $\operatorname{dist}_{\rho_M}(f,E)=a$.
If $a<1/2$, choose $g\in E$ with $\norm{f-g}<1/2$; since $H_M(f-g)<1/2$, we have $\operatorname{dist}_{\rho_M}(f,E)<1/2$.
Applying this observation to the peak fiber, its $\rho_M$-distance is at least $1/2$ exactly when $1-f(x)\ge1/2$, in which case it equals $1-f(x)$.
Otherwise $f(x)>1/2$, and the $\rho_M$-distance to the zero fiber equals $f(x)$. This proves the formula.
\end{proof}

\begin{proposition}\label{composition}
Under \eqref{weights}, there exists a unique diffeomorphism $\sigma:N\to M$ such that
\[
 \Delta f=f\circ\sigma\qquad(f\in\Sp_M).
\]
\end{proposition}
\begin{proof}
Let $\sigma:N\to M$ be the bijection obtained in Proposition~\ref{fibers}.
If $M$ consists of a single point, so does $N$, and both positive spheres consist only of $\one$.
In this case, $\Delta f=f\circ\sigma$ for every $f\in\Sp_M$.

Otherwise, since $\Delta$ is a surjective isometry, Proposition~\ref{fibers} gives, for every $f\in\Sp_M$ and $y\in N$,
\[
 \operatorname{dist}_{\rho_N}(\Delta f,\mathcal P_y^N)
 =\operatorname{dist}_{\rho_M}(f,\mathcal P_{\sigma(y)}^M)\qquad\text{and}\qquad
 \operatorname{dist}_{\rho_N}(\Delta f,\mathcal Z_y^N)
 =\operatorname{dist}_{\rho_M}(f,\mathcal Z_{\sigma(y)}^M).
\]
Applying Lemma~\ref{evaluation} on both spaces yields $(\Delta f)(y)=f(\sigma(y))$ for all $f\in\Sp_M$ and $y\in N$.
Uniqueness follows because the strictly positive functions constructed in Proposition~\ref{fibers} show that $\Sp_M$ separates points.

As in \cite[Proposition~2.3]{Lin}, the positive sphere spans the ambient space.
For any $a\in C^\infty(M,\R)$, choose $C>\norm a$ and write
\[
 a=\norm{a+C}\frac{a+C}{\norm{a+C}}-C\one.
\]
Both $(a+C)/\norm{a+C}$ and $\one$ belong to $\Sp_M$.
Thus $\Sp_M$ spans $C^\infty(M,\R)$ over $\R$ and, by taking real and imaginary parts, $C^\infty(M,\C)$ over $\C$.
Since $f\circ\sigma=\Delta f\in C^\infty(N,\R)$ for every $f\in\Sp_M$, the spanning property implies that $a\circ\sigma\in C^\infty(N,\R)$ for every $a\in C^\infty(M,\R)$.

To see that $\sigma$ is continuous, fix $y\in N$ and an open neighborhood $U$ of $\sigma(y)$, and choose a smooth cutoff $\eta$ supported in $U$ with $\eta(\sigma(y))=1$.
Then $\{z\in N:(\eta\circ\sigma)(z)>1/2\}$ is an open neighborhood of $y$ mapped into $U$.
Multiplying local coordinate functions around $\sigma(y)$ by a smooth cutoff equal to one on a smaller neighborhood and extending by zero gives globally smooth functions on $M$.
Their pullbacks are smooth and, by continuity, agree with the coordinate components of $\sigma$ on an open neighborhood of $y$.
Thus $\sigma$ is smooth; the same argument for $\Delta^{-1}$ shows that $\sigma^{-1}$ is smooth.
\end{proof}

\section{Riemannian rigidity}\label{sec:riemannian}
The interval argument of Lin~\cite[Lemmas~4.5--4.6 and Corollary~4.11]{Lin} isolates a first-order term and uses oscillatory tests.
Here we use the cumulative norm of order $J$ and localized oscillations to recover the cotangent norm at each point.
Once a diffeomorphism is given, preservation of distances to the constant function one suffices for this reconstruction under the weaker bound $W\le1$.
Retain the notation $J$ and $V$ from Section~\ref{sec:metric}.

\begin{lemma}\label{isolate}
Let $\sigma:N\to M$ be a diffeomorphism satisfying
\begin{equation}\label{onecentered}
 \rho_N(f\circ\sigma,\one)=\rho_M(f,\one)
 \qquad(f\in\Sp_M).
\end{equation}
There exists a constant $C>0$, depending only on the weights, such that
\[
 q_J^N(h\circ\sigma)=q_J^M(h)
\]
whenever $h\in C^\infty(M,\R)$ is nonnegative, $\min_M h=0$, and $q_J^M(h)>C\norm h$.
\end{lemma}
\begin{proof}
Choose $V<d<W$ and $c>0$ such that $W\phi(c)=d$, and set $C=c/d$.
For such an $h$, put $s=c/q_J^M(h)$.
Then $s\norm h<d<1$, and $\min_M h=0$ ensures that $\one-sh\in\Sp_M$.
Since $q_J^M(sh)=c$, the decomposition \eqref{finiteorder} gives
\[
 \rho_M(\one-sh,\one)=W\phi(c)=d.
\]
By \eqref{onecentered}, $\rho_N(\one-s(h\circ\sigma),\one)=d$.
As $s\norm{h\circ\sigma}=s\norm h<d$ and $V<d$, \eqref{finiteorder} on $N$ yields
\[
 W\phi(sq_J^N(h\circ\sigma))=d=W\phi(c).
\]
Strict monotonicity of $\phi$ gives $sq_J^N(h\circ\sigma)=c=sq_J^M(h)$, as required.
\end{proof}

\begin{lemma}\label{oscillatory}
Let $U$ be a coordinate neighborhood in $M$, let $u\in C^\infty(U,\R)$, and let $\chi\in C_c^\infty(U,\R)$.
For a fixed $\theta\in\R$ and positive integers $k$, define $h_k=\chi(1+\cos(ku+\theta))$ on $U$ and extend $h_k$ by zero outside $U$.
For every positive integer $r$,
\begin{equation}\label{oscillation}
 \nabla_M^r h_k
 = k^r\chi\cos(ku+\theta+r\pi/2)(du)^{\otimes r}
   + R_{r,k}
 \quad\text{on }U,
\end{equation}
where $\sup_U|R_{r,k}|=O(k^{r-1})$ as $k\to\infty$.
\end{lemma}
\begin{proof}
At order one the remainder is $(1+\cos(ku+\theta))d\chi$.
Inductively, each remainder term is of the form $k^\ell a(ku+\theta)T$, where $0\le\ell\le r-1$, $a$ is a linear combination of a constant, sine and cosine, and $T$ is a fixed smooth covariant $r$-tensor field compactly supported in $U$.
Differentiating such a term increases the degree in $k$ by at most one.
In the leading term of \eqref{oscillation}, only differentiation of the cosine produces a term of degree $r+1$, with coefficient $\chi(du)^{\otimes(r+1)}$ and the phase shifted by $\pi/2$.
This proves the expansion by induction. All remainder coefficients are fixed and compactly supported in $U$, giving the uniform bound.
\end{proof}

\begin{proposition}\label{riemannian}
Let the common weights satisfy $W\le1$. If a diffeomorphism $\sigma:N\to M$ satisfies \eqref{onecentered}, then it is a Riemannian isometry.
\end{proposition}
\begin{proof}
If $M$ is zero-dimensional, so is $N$, and every bijection between them is a Riemannian isometry.
Assume henceforth that $M$ has positive dimension.
Fix $x\in N$, put $y=\sigma(x)$, and choose a covector $\xi\in T_y^*M$ with $|\xi|_{g_M}=1$.
In centered coordinates $z^i$ at $y$, write $\xi=\sum_i a_i\,dz^i_y$ and take $u=\sum_i a_i z^i$.
Then $u(y)=0$ and $du_y=\xi$.
Given $\varepsilon>0$, choose a coordinate neighborhood $U$ of $y$ such that $M\setminus U\ne\varnothing$ and $|du|_{g_M}\le1+\varepsilon$ on $U$.
Take a smooth cutoff $\chi$ compactly supported in $U$ and equal to one near $y$.
Set
\[
 h_k=\chi\bigl(1+\cos(ku-J\pi/2)\bigr)
\]
on $U$ and extend by zero.
Then $h_k\ge0$, $\min_M h_k=0$ and $\norm{h_k}\le2$.

By Lemma~\ref{oscillatory} with $\theta=-J\pi/2$, and the identity $|\alpha^{\otimes J}|=|\alpha|^J$ for every real covector $\alpha$,
\[
 \nabla_M^J h_k(y)=k^J\xi^{\otimes J}+O(k^{J-1}),\qquad
 \norm{\nabla_M^J h_k}\le k^J(1+\varepsilon)^J+O(k^{J-1}).
\]
All lower-order derivatives, including the function itself, are $O(k^{J-1})$ in uniform norm.
Consequently,
\begin{equation}\label{oscillationbounds}
 1\le\liminf_{k\to\infty} k^{-J}q_J^M(h_k)
 \le\limsup_{k\to\infty} k^{-J}q_J^M(h_k)\le (1+\varepsilon)^J.
\end{equation}
Since $q_J^M(h_k)\to\infty$ while $\norm{h_k}\le2$, Lemma~\ref{isolate} gives $q_J^N(h_k\circ\sigma)=q_J^M(h_k)$ for all sufficiently large $k$.

Apply Lemma~\ref{oscillatory} on the coordinate neighborhood $\sigma^{-1}(U)$ with phase $u\circ\sigma$ and cutoff $\chi\circ\sigma$.
At $x$, we have $(u\circ\sigma)(x)=0$, $(\chi\circ\sigma)(x)=1$, and $d(u\circ\sigma)_x=(d\sigma_x)^*\xi$.
Hence
\[
 \nabla_N^J(h_k\circ\sigma)(x)
 =k^J\bigl((d\sigma_x)^*\xi\bigr)^{\otimes J}+O(k^{J-1}).
\]
Taking norms and using \eqref{oscillationbounds}, we obtain
\[
 |(d\sigma_x)^*\xi|_{g_N}^J
 \le \limsup_{k\to\infty} k^{-J}q_J^N(h_k\circ\sigma)
 =\limsup_{k\to\infty} k^{-J}q_J^M(h_k)
 \le (1+\varepsilon)^J.
\]
The chart, phase and cutoff are fixed as $k\to\infty$.
Letting $\varepsilon\downarrow0$ and using homogeneity gives $|(d\sigma_x)^*\xi|_{g_N} \le|\xi|_{g_M}$ for every covector $\xi\in T_y^*M$.
Since pullback by $\sigma$ maps $\Sp_M$ bijectively onto $\Sp_N$, condition \eqref{onecentered} also holds with the spaces interchanged and $\sigma$ replaced by $\sigma^{-1}$.
Applying the same estimate to $\sigma^{-1}$ and the covector $(d\sigma_x)^*\xi$ gives
\[
 |\xi|_{g_M}\le |(d\sigma_x)^*\xi|_{g_N}.
\]
Thus $(d\sigma_x)^*$ preserves the cotangent norms, and duality and polarization give $\sigma^*g_M=g_N$.
\end{proof}

\begin{theorem}\label{main}
For common weights satisfying \eqref{weights}, every surjective $(\rho_M,\rho_N)$-isometry $\Delta:\Sp_M\to\Sp_N$ has the form
\[
 \Delta f=f\circ\sigma\qquad(f\in\Sp_M)
\]
for a unique Riemannian isometry $\sigma:N\to M$.
Conversely, every Riemannian isometry $\sigma:N\to M$ induces a surjective $(\rho_M,\rho_N)$-isometry between the positive spheres.
For either $\F=\R$ or $\F=\C$, the pullback operator $\sigma^*:f\mapsto f\circ\sigma$ is the unique $\F$-linear extension of $\Delta$ and is a surjective $(\rho_M,\rho_N)$-isometry.
\end{theorem}
\begin{proof}
By Proposition~\ref{composition}, there exists a unique diffeomorphism $\sigma:N\to M$ such that $\Delta f=f\circ\sigma$ for every $f\in\Sp_M$.
Since $\Delta\one=\one$ and $\Delta$ is an isometry, condition \eqref{onecentered} holds. Proposition~\ref{riemannian} therefore shows that $\sigma$ is a Riemannian isometry.

Conversely, a Riemannian isometry $\sigma:N\to M$ intertwines the Levi-Civita connections.
Thus, for every $f\in C^\infty(M,\F)$, we have
\[
 \nabla_N^j(\sigma^*f)=\sigma^*(\nabla_M^j f)\qquad(j\ge0).
\]
Since pullback by the Riemannian isometry $\sigma$ preserves the pointwise tensor norms and $\sigma$ is surjective, we obtain
\[
 q_n^N(f\circ\sigma)=q_n^M(f)\qquad(n\ge0).
\]
Hence, by \eqref{metric}, pullback by $\sigma$ is a surjective $\F$-linear $(\rho_M,\rho_N)$-isometry mapping $\Sp_M$ onto $\Sp_N$.
Uniqueness of the $\F$-linear extension follows from the spanning property established in the proof of Proposition~\ref{composition}.
\end{proof}

When $\F=\C$, the requirement of complex linearity is essential for uniqueness of the extension: pointwise conjugation preserves the metric and fixes every positive function, so composing pullback with conjugation gives a distinct real-linear isometric extension.

\begin{corollary}[Characterization of Riemannian metrics]\label{metricuniqueness}
Let $M$ be a nonempty compact smooth manifold without boundary equipped with two Riemannian metrics $g_1$ and $g_2$.
Let $\rho_1$ and $\rho_2$ be the corresponding metrics defined by \eqref{metric} with common weights satisfying
\[
 w_n>0,\qquad w_n\longrightarrow0,\qquad
 W:=\sup_{n\ge1}w_n\le1.
\]
Then the following conditions are equivalent:
\begin{enumerate}
 \item $g_1=g_2$.
 \item $\rho_1=\rho_2$ on $C^\infty(M,\F)$.
 \item $\rho_1(f,\one)=\rho_2(f,\one)$ for every $f$ in the common positive sphere.
\end{enumerate}
\end{corollary}
\begin{proof}
Since $W\le1$, the positive sphere is independent of the Riemannian metric.
The implications $(1)\Rightarrow(2)\Rightarrow(3)$ follow directly from the definitions.
Under condition~$(3)$, the identity map from $(M,g_2)$ onto $(M,g_1)$ satisfies \eqref{onecentered}.
Proposition~\ref{riemannian} shows that it is a Riemannian isometry, so $g_1=g_2$.
\end{proof}

The pointwise identification of functions in condition~(3) is essential.
On the circle, take $g_1=dt^2$ and let $F$ be the diffeomorphism induced by $t\mapsto t+\tfrac12\sin t$.
Then $g_2=F^*g_1=(1+\tfrac12\cos t)^2dt^2$ differs from $g_1$, whereas pullback by $F$ gives an isometry between the two positive spheres and fixes the constant function one.

\begin{corollary}[The circle]\label{circle}
Let $M=\R/2\pi\mathbb Z$ have its arc-length metric.
For $w_n=2^{-n}$, the metric on its smooth functions takes the form
\[
 \rho_M(f,g)=\max\left\{\norm{f-g},
    \sup_{n\ge1}2^{-n}\phi(\norm{(f-g)^{(n)}})\right\}.
\]
Every surjective isometry of its positive sphere is given by pullback along $t\mapsto a+t$ or $t\mapsto a-t$ modulo $2\pi$.
Each such pullback is the unique $\F$-linear isometric extension.
\end{corollary}
\begin{proof}
In an arc-length coordinate, $\norm{\nabla^j h}=\norm{h^{(j)}}$.
Since the weights are decreasing, the metric formula follows from \eqref{derivativeonly} (see also~\cite[Proposition~4.9]{Lin} for the interval).
The conclusion follows from Theorem~\ref{main}, since the Riemannian isometries of the circle are precisely its rotations and reflections.
\end{proof}

\begin{remark}[The metric assumptions]\label{weightbound}
Proposition~\ref{riemannian}, Theorem~\ref{main} and Corollary~\ref{metricuniqueness} remain valid if $\phi(t)=t/(1+t)$ is replaced on both spaces by any continuous strictly increasing subadditive function $\phi:[0,\infty)\to[0,1)$ with $\phi(0)=0$ and $\lim_{t\to\infty}\phi(t)=1$.
These assumptions suffice for Lemma~\ref{basic}, the large-distance criterion \eqref{largedistance}, and the decomposition \eqref{finiteorder}.
They also justify the choice of $c$ and the use of injectivity in Lemma~\ref{isolate}, so the reconstruction arguments remain valid. The derivative bounds in the ball formulas then use $\phi^{-1}(r/w_n)$ for $w_n>r$, and $\phi^{-1}(r/W)$ in \eqref{isolatedball} and \eqref{isolatednorm}.
The derivative-only representation \eqref{derivativeonly} holds for such a transform whenever $W\phi(t)\le t$ for all $t\ge0$.

The bound $W\le1/2$ is used in Lemma~\ref{evaluation}, whereas the peak- and zero-fiber reconstruction only requires $W\le1$.
If $W>1/2$ and $1-W<f(x)<W$, both uniform fiber distances lie below $W$, so the large-distance argument no longer determines $f(x)$ in this range.
The present proof does not settle whether Theorem~\ref{main} extends to positive null sequences with $1/2<W\le1$.
\end{remark}

\section{Augmentation by finitely many isolated points}\label{sec:augmentation}
We extend Theorem~\ref{main} to smooth function spaces augmented by finitely many independent scalar coordinates, represented by isolated points.
Related disjoint-union representations were used for anchored Sobolev spaces in~\cite{LinSob}, and the corresponding permutations of finite coordinates in smooth interval spaces were obtained in~\cite[Theorem~2.1 and Proposition~4.4]{Lin}.

Throughout this section assume \eqref{weights} and that every connected component of $M$ and $N$ has positive dimension.
Let $A$ and $B$ be finite discrete spaces, possibly empty, and set $X=A\sqcup M$ and $Y=B\sqcup N$, with the disjoint-union topology.
Define
\[
 \mathcal E(X,\F):=\{F\in C(X,\F):F|_M\in C^\infty(M,\F)\}
 \cong\F^A\oplus C^\infty(M,\F).
\]
Here $\F^A$ denotes the space of scalar functions on $A$.
Equip $\mathcal E(X,\F)$ with the metric
\begin{equation}\label{augmetric}
 \begin{aligned}
 \rho_X(F,G)&:=\max\{\norm{(F-G)|_A},\rho_M(F|_M,G|_M)\}\\
 &=\max\{\norm{F-G},H_M((F-G)|_M)\},
 \end{aligned}
\end{equation}
where $\norm{(F-G)|_A}=0$ if $A=\varnothing$. Use analogous notation on $Y$.
By Lemma~\ref{basic}, $\rho_X$ is a complete translation-invariant metric inducing the product Fr\'echet topology.
Since $H_M((F-G)|_M)<W\le1/2$, the large-distance criterion \eqref{largedistance} holds on $X$, and the corresponding positive sphere is
\[
 \Sp_X=\{F\in\mathcal E(X,\F):\norm F=1,\ F(x)\in[0,\infty)\ (x\in X)\}.
\]
The positive-dimension assumption ensures that $A$ is exactly the set of isolated points of $X$.
Since $X$ need not be a manifold of fixed dimension, the following extension does not follow directly from Theorem~\ref{main}.

\begin{theorem}\label{augprop}
Let $\Delta:(\Sp_X,\rho_X)\to(\Sp_Y,\rho_Y)$ be a surjective isometry.
Then there exists a unique homeomorphism $\theta:Y\to X$ satisfying
\[
 \Delta F=\theta^*F=F\circ\theta\qquad(F\in\Sp_X)
\]
and
\[
 \theta(B)=A,\qquad \theta(N)=M,\qquad
 \sigma:=\theta|_N:N\to M\text{ is a Riemannian isometry}.
\]
Conversely, each such $\theta$ induces a surjective positive-sphere isometry by pullback.
This pullback $\theta^*$ is the unique $\F$-linear extension of $\Delta$, and it is a surjective isometry of the ambient spaces.
\end{theorem}
\begin{proof}
We first verify the conditions needed for the reconstruction arguments of Section~\ref{sec:evaluations}.
The space $X$ is compact Hausdorff, and $\mathcal E(X,\R)$ is a unital subalgebra of $C(X,\R)$.
For compact $K\subseteq X$ and an open neighborhood $U$ of $K$, combine a smooth cutoff on $M$ equal to one on $K\cap M$ and supported in $U\cap M$ with the characteristic function of $K\cap A$ on $A$.
The resulting $\eta\in\mathcal E(X,\R)$ satisfies $0\le\eta\le1$, $\eta|_K=1$ and $\operatorname{supp}\eta\subseteq U$.

Strictly positive singleton peak functions are obtained by extending the functions $u_x$ from the proof of Proposition~\ref{fibers} by $1/2$ on $A$ for $x\in M$, or by taking $(\one+\one_{\{a\}})/2$ for $a\in A$, where $\one_{\{a\}}$ is the characteristic function on $X$.
Since $X$ contains at least two points, the cutoff property also ensures that every zero fiber is nonempty.
The corresponding properties hold on $Y$.

Having verified compactness, the algebraic and separation properties, and the large-distance criterion, we may apply the fiber-reconstruction and evaluation arguments of Lemma~\ref{order}, Proposition~\ref{fibers} and Lemma~\ref{evaluation} to $X$ and $Y$.
They yield a unique bijection $\theta:Y\to X$ such that
\[
 \Delta F=F\circ\theta\qquad(F\in\Sp_X).
\]
The cutoff argument in the proof of Proposition~\ref{composition} establishes continuity: pullbacks of cutoffs supported in open neighborhoods are continuous and detect those neighborhoods. Since $Y$ is compact and $X$ is Hausdorff, $\theta$ is a homeomorphism.

As $M$ and $N$ have positive dimension, the sets of isolated points of $X$ and $Y$ are precisely $A$ and $B$, respectively.
The homeomorphism $\theta$ therefore satisfies $\theta(B)=A$ and $\theta(N)=M$.
Put $\sigma=\theta|_N:N\to M$.

For each $f\in\Sp_M$, denote by $\widehat f$ its extension by zero on $A$.
The map $f\mapsto\widehat f$ identifies $(\Sp_M,\rho_M)$ isometrically with the subset of $(\Sp_X,\rho_X)$ consisting of functions vanishing on $A$.
Since $\theta(B)=A$, the composition representation of $\Delta$ implies that $\Delta$ maps this subset bijectively onto the subset of $\Sp_Y$ consisting of functions vanishing on $B$.
It follows that
\[
 \Sp_M\longrightarrow\Sp_N,\qquad f\longmapsto f\circ\sigma,
\]
is a surjective $(\rho_M,\rho_N)$-isometry.
By Theorem~\ref{main} and the fact that $\Sp_M$ separates points of $M$, the map $\sigma$ is a Riemannian isometry.

Conversely, every such $\theta$ induces an $\F$-linear bijection $\theta^*:F\mapsto F\circ\theta$ preserving the uniform distance on the discrete part and, by Theorem~\ref{main}, the metric on the manifold part.
Hence \eqref{augmetric} shows that $\theta^*$ is a surjective isometry, and it maps $\Sp_X$ onto $\Sp_Y$.
The spanning argument in the proof of Proposition~\ref{composition} applies to $\mathcal E(X,\F)$ as well, proving uniqueness of the $\F$-linear extension.
\end{proof}
In particular, the augmented positive spheres are isometric if and only if $|A|=|B|$ and $M$ and $N$ are Riemannian isometric.

\section*{Acknowledgments}
The author acknowledges the use of OpenAI's ChatGPT to assist in refining and checking mathematical arguments and revising the \LaTeX{} manuscript.
The author has independently reviewed and verified all mathematical arguments and bibliographic references and takes full responsibility for the correctness and content of this manuscript.

\end{document}